\documentclass[11pt, reqno]{amsart}
\usepackage[T1]{fontenc}
\usepackage{amsfonts}
\usepackage{amsmath}
\usepackage{amsthm}
\usepackage{amssymb}
\usepackage[textwidth=16.5cm, textheight=22.3cm, hmarginratio=1:1, vmarginratio=1:1]{geometry}
\usepackage{graphicx}
\usepackage{xcolor}
\usepackage{mathtools}
\usepackage[colorlinks=true, linkcolor=blue]{hyperref}
\usepackage{cleveref}
\usepackage[english]{babel}
\usepackage{lineno}
\usepackage{float}

\newtheorem{theorem}{Theorem}[section]

\newtheorem{lemma}[theorem]{Lemma}
\newtheorem{conjecture}[theorem]{Conjecture}

\usepackage{tikz}
\usetikzlibrary{positioning}
\usetikzlibrary{decorations,arrows}
\usetikzlibrary{decorations.markings}
\numberwithin{equation}{section}

\newcommand{\Prob}{\mathbb{P}}
\newcommand{\E}{\mathbb{E}}
\DeclareMathOperator{\Var}{Var}
\DeclareMathOperator{\Cov}{Cov}
\newcommand{\edges}{\mathcal{E}}
\newcommand{\selected}{\mathcal{L}}
\newcommand{\sci}{\chi'_s}

\usepackage{rustic}
\usepackage[T1]{fontenc}

\emergencystretch=\maxdimen
\title{Strong edge coloring via random star forests}
\author{Runze Wang}
\address[]{Department of Mathematics and Computer Science, Augustana College, Rock Island, IL 61201, USA}
\email{runze.w@hotmail.com}
\thanks{}

\begin{document}

\sloppy

\begin{abstract}
A strong edge coloring assigns distinct colors to any two edges that are incident or joined by a third edge. We prove that every finite simple graph of sufficiently large maximum degree $\Delta$ admits a strong edge coloring with at most $1.3332\Delta^2$ colors, which substantially narrows the gap to the coefficient $1.25$ conjectured by Erd\H{o}s and Ne\v{s}et\v{r}il. We use the Lov\'asz Local Lemma to assign edges to ordered random star forests. Local sampling and a coloring extension argument sharpen the bound. As an application, we prove an upper bound of $0.33332\theta^2$ for graphs of sufficiently large Ore-degree $\theta$.
\end{abstract}
\maketitle

\section{Introduction}\label{sec:intro}

All graphs in this paper are finite and simple. Two distinct edges of a graph $G$ \emph{conflict} if they are incident or joined by a third edge. A \emph{strong edge coloring} of $G$ assigns distinct colors to conflicting edges. The \emph{strong chromatic index} of $G$, denoted by $\sci(G)$, is the minimum number of colors in a strong edge coloring of $G$. Let $\Delta=\Delta(G)$ denote the maximum degree of $G$.

Erd\H{o}s and Ne\v{s}et\v{r}il~\cite{EN} proposed the following conjecture.
\begin{conjecture}[Erd\H{o}s and Ne\v{s}et\v{r}il~\cite{EN}]\label{conj:en}
Let $G$ be a graph with maximum degree $\Delta$. Then
\begin{align*}
 \sci(G)\le
 \begin{cases}
   \frac{5}{4}\Delta^2 & \text{if $\Delta$ is even},\\
   \frac{5}{4}\Delta^2-\frac{1}{2}\Delta+\frac{1}{4} & \text{if $\Delta$ is odd}.
 \end{cases}
\end{align*}
\end{conjecture}
Both conjectured bounds are sharp, as each can be attained by a balanced blow-up of $C_5$ with part sizes differing by at most $1$.

For sufficiently large $\Delta$, Molloy and Reed~\cite{MR} proved the first nontrivial upper bound $\sci(G)\le 1.998\Delta^2$. Subsequent improvements were obtained in~\cite{BPP,BJ,HDK}. Recently, Davey, Hurley, de Joannis de Verclos, Kang, and Volec~\cite{DHDKV} reduced the coefficient to $1.73$ using local flag algebras, and Wang~\cite{Wang} strengthened their method to obtain $1.6388$. In this paper, we substantially reduce the coefficient to below $1.3332$.

\begin{theorem}\label{thm:main}
Let $G$ be a graph of sufficiently large maximum degree $\Delta$. Then
\begin{align*}
 \sci(G)\le 1.333168\Delta^2.
\end{align*}
\end{theorem}

This coefficient should be treated as $\frac{4}{3}-\epsilon$. We obtain the asymptotic coefficient $\frac{4}{3}$ using ordered random star forests and the Lov\'asz Local Lemma, inspired by the random-order approach of Luo, Yu, and Zhou~\cite{LYZ} for bipartite graphs. Local sampling and a coloring extension argument yield the saving $\epsilon$.

For $v\in V(G)$, let $N(v)$ denote its neighborhood and let $d(v)=|N(v)|$. The \emph{Ore-degree} of $G$ is
\begin{align*}
 \theta=\theta(G)=\max_{xy\in E(G)}\bigl(d(x)+d(y)\bigr).
\end{align*}
Chen, Huang, Yu, and Zhou~\cite{CHYZ} proposed an Ore-degree analogue of Conjecture~\ref{conj:en}, stating that $\sci(G)\le \frac{5}{16}\theta^2+O(\theta)$. Balanced blow-ups of $C_5$ show that the leading coefficient $\frac{5}{16}$ is sharp.

Combining the star forest construction with Theorem~\ref{thm:main} on induced subgraphs gives the following bound, where the coefficient is approximately $0.02$ away from the conjectured $\frac{5}{16}=0.3125$.

\begin{theorem}\label{thm:ore}
Let $G$ be a graph of sufficiently large Ore-degree $\theta$. Then
\begin{align*}
 \sci(G)\le 0.333315874\,\theta^2.
\end{align*}
\end{theorem}

In Section~\ref{sec:stars}, we construct ordered star forests and use the Lov\'asz Local Lemma to assign edges to them. In Section~\ref{sec:extension}, we prove a coloring extension lemma for small edge cuts. In Section~\ref{sec:sampling}, we estimate edge inclusion probabilities by local sampling. In Section~\ref{sec:conclusion}, we prove Theorem~\ref{thm:main}. In Section~\ref{sec:ore}, we prove Theorem~\ref{thm:ore} using a finite projective plane.

For $U\subseteq V(G)$, let $\partial U$ denote the set of edges with exactly one endpoint in $U$. Let $X$ be the graph with vertex set $E(G)$ in which two vertices are adjacent if their corresponding edges conflict. Thus $\sci(G)=\chi(X)$. For $\edges\subseteq E(G)$, the graph $X[\edges]$ records conflicts in $G$ between edges of $\edges$. Let $\Prob$, $\E$, $\Var$, and $\Cov$ denote probability, expectation, variance, and covariance, respectively. We use $\log$ for the natural logarithm. All asymptotic estimates are uniform in the graphs and edges under consideration.

\section{Random star forests}\label{sec:stars}

A star consists of a center joined to each of its leaves. A star forest is a graph whose nontrivial components are stars. Assign each vertex $v$ an exponential time $\xi_v$ of mean $1$ and a uniform random order on $N(v)$, with all choices independent. Initially all vertices are uncovered. Process them in increasing order of their times. Whenever an uncovered vertex $x$ is reached, choose it as a center and let its uncovered neighbors be its leaves. Cover $x$ and those leaves. Order the edges of the resulting star forest by the times of their centers and then by the positions of their leaves in the chosen neighborhood orders.

Let $D\ge\max\{2,\Delta(G)\}$ be an integer and let $T=\frac{\log D}{D}$. Only stars with centers chosen by time $T$ enter the edge sets below. For a star edge $xy$ with center $x$, let $P_{xy}$ be the number of vertices of $N(x)\cup N(y)$ covered strictly before $x$ is chosen. Let $r_x(y)$ be the number of leaves at $x$ that precede $y$. For each positive integer $k$, let $F_k$ consist of the star edges $xy$ for which
\begin{align}
 P_{xy}+r_x(y)<k. \label{eq:membership}
\end{align}
Each $F_k$ has the order inherited from the forest. No earlier center can be adjacent to $x$ or $y$, since both are uncovered when $x$ is chosen. Consequently a conflicting edge of an earlier star must have its leaf in $N(x)\cup N(y)$. These leaves are distinct and are already covered. At most $r_x(y)$ earlier edges have center $x$. It follows that each edge of $F_k$ conflicts with at most $k-1$ earlier edges of $F_k$.

\begin{lemma}\label{lem:forestcopies}
Let $I\subseteq\{1,2,\ldots,3D\}$, let $\edges\subseteq E(G)$, and let $\ell=\lceil\sqrt D\rceil$. Assume that
\begin{align*}
 \sum_{k\in I}\Prob(e\in F_k)\ge m_e-o(1)\qquad(e\in\edges),
\end{align*}
where the $m_e$ lie between two fixed positive constants and the error is uniform as $D\to\infty$. For all sufficiently large $D$, one can choose $\ell$ realizations of $F_k$ for each $k\in I$ so that, after possibly deleting edges from these realizations, every $e\in\edges$ is in at least $(m_e-o(1))\ell$ of the resulting subforests. Each edge in a subforest of index $k$ conflicts with at most $k-1$ earlier edges in that subforest.
\end{lemma}

\begin{proof}
We first ensure that membership of an edge depends only on random variables near its endpoints. Let $d=\lceil20\log D\rceil$. In each $F_k$, omit an edge $e$ if some simple path of length $d$ starts within distance $3$ of an endpoint of $e$ and its vertex times are strictly decreasing and at most $T$. For a fixed edge, the probability that such a path exists is at most
\begin{align*}
 O(D^3)D^d\,\frac{(1-e^{-T})^{d+1}}{(d+1)!}
 \le O(D^2)\left(\frac{\exp(1)\log D}{d+1}\right)^{d+1}
 \le D^{-4}
\end{align*}
for sufficiently large $D$. Here we count the possible paths, and all $(d+1)!$ relative orders of their times are equally likely. To test \eqref{eq:membership}, it suffices to know which vertices within distance $2$ of the endpoints become centers by time $T$, their times, and the orders at the endpoints. Whether a vertex becomes a center depends only on the decisions at its earlier neighbors. Tracing these decisions follows paths of strictly decreasing times. If no path as above exists, this determines membership using only the random variables within distance $d+3$ of the endpoints. The existence of such a path is itself determined within that distance. Since $|I|\le3D$, omitting these edges changes the sum of probabilities by $o(1)$.

For each $k\in I$, sample $\ell$ subforests according to the modified distribution of $F_k$. Take all these samples independently. Let $\varepsilon_D\to0$ be such that each $e\in\edges$ belongs to at least $(m_e-\varepsilon_D)\ell$ copies in expectation. The Chernoff bound shows that the probability of fewer than $(m_e-\varepsilon_D-D^{-\frac{1}{8}})\ell$ occurrences is at most $\exp(-\Omega(D^{\frac{1}{4}}))$, uniformly in $e$. Two such events depend on disjoint variables if the distance between their endpoint sets exceeds $2(d+3)$. Each event is therefore independent of the collection of all but $\exp(O((\log D)^2))$ other events. The symmetric Lov\'asz Local Lemma~\cite{AS} gives the asserted copies.
\end{proof}

\begin{lemma}\label{lem:transfer}
Under the hypotheses of Lemma~\ref{lem:forestcopies}, if $m_e=m_0$ for every $e\in\edges$, then
\begin{align*}
 \chi(X[\edges])\le \frac{1}{m_0}\sum_{k\in I}k+o(D^2).
\end{align*}
\end{lemma}
\begin{proof}
Let the subforests be as in Lemma~\ref{lem:forestcopies}. Let $A=(m_0-o(1))\ell$ be a common lower bound on the number of subforests containing any given edge in $\edges$. Independently for each $e\in\edges$, assign $e$ uniformly to a subforest containing it. Fix a subforest of index $k$ and an edge $e$ in it. The number of earlier edges that conflict with $e$ and are assigned to the subforest is a sum of independent indicators. Its mean is at most $\frac{k}{A}=O(\sqrt{D})$. By Bernstein's inequality, the probability that this number exceeds $\frac{k}{A}+D^{\frac{3}{8}}$ is at most $\exp(-\Omega(D^{\frac{1}{4}}))$. Each event involves only assignments at neighbors of $e$ in $X$. Since $X$ has maximum degree at most $2D(D-1)$, the number of other events with an assignment variable in common is $O(D^4\ell|I|)$. The local lemma gives an assignment satisfying all the bounds.

Color the assigned edges in the order of each subforest, using disjoint palettes for different subforests. Greedy coloring uses at most
\begin{align*}
 \frac{\ell}{A}\sum_{k\in I}k+
 O\bigl(\ell|I|(1+D^{\frac{3}{8}})\bigr)
 =\frac{1}{m_0}\sum_{k\in I}k+o(D^2)
\end{align*}
colors, as claimed.
\end{proof}

\subsection{The first center near a fixed edge}
We now begin the proof of Theorem~\ref{thm:main}. Take two disjoint copies of $G$ and join the copies of every vertex with degree less than $\Delta$. This increases each degree below $\Delta$ by $1$ and preserves an induced copy of $G$. Repeating the operation at most $\Delta$ times gives a $\Delta$-regular graph whose strong edge colorings restrict to $G$. We may therefore assume that $G$ is $\Delta$-regular and take $D=\Delta$ in the forest construction.

Fix an edge $e=xy$. Let $B=N(x)\cup N(y)$, $\beta=\frac{|B|}{\Delta}$, and $\delta=2-\beta$. Thus $1\le\beta\le2$ and $|N(x)\cap N(y)|=\delta\Delta$. In the process continued beyond $T$, let $\tau$ denote the time at which the first center in $B$ is chosen. Let
\begin{align}
 s=\frac{25}{42},\qquad b_T=\left\lceil\frac{1}{T}\right\rceil,\qquad
 m=2\Delta+b_T,\qquad
 f(w)=
 \begin{cases}
  \frac{(s-w)^2}{s^2(1-w)},& 0\le w<s,\\
  0,&w\ge s.
 \end{cases} \label{eq:f}
\end{align}
Let $U_e$ be the number of vertices of $B$ covered strictly before $\tau$, divided by $\Delta$, and let $\Psi_e=\frac{1}{2}\E[f(U_e)]$.

\begin{lemma}\label{lem:inclusion}
For every edge $e$,
\begin{align}
 \sum_{s\Delta<k\le m}\Prob(e\in F_k)
 \ge\frac{3}{2}-s^2\Psi_e-o(1). \label{eq:inclusion}
\end{align}
\end{lemma}
\begin{proof}
Condition on all vertex times outside $B$. Run the process on the induced subgraph $G-B$. For $z\in B$, let $s_z$ be the first time a neighbor of $z$ becomes a center in this process, with $s_z=\infty$ if no neighbor of $z$ becomes a center. Until the first center in $B$ is chosen, the two processes have the same centers outside $B$. Thus $\tau$ is the minimum of the times $\xi_z$ for which $z\in B$ and $\xi_z<s_z$. For $t\ge0$, let $A(t)=\{z\in B:s_z>t\}$, and let $S(t)$ be the conditional probability that $\tau>t$. Almost surely, $\tau>t$ if and only if $\xi_z>\min\{t,s_z\}$ for every $z\in B$. Independence gives
\begin{align}
 S(t)=\exp\left(-\sum_{z\in B}\min\{t,s_z\}\right),\qquad
 -S'(t)=|A(t)|S(t) \quad\text{for almost every }t. \label{eq:survival}
\end{align}
Neither endpoint has a neighbor outside $B$, so $s_x=s_y=\infty$. Thus $\tau$ is finite almost surely. For either endpoint $i$, conditional on $\tau>t$, the residual time $\xi_i-t$ is exponential of rate $1$. Hence the conditional density, given the times outside $B$, for $i$ to be the first center in $B$ at time $t$ is $S(t)$. Also $U_e=\frac{|B|-|A(\tau)|}{\Delta}$ almost surely. The edge $e$ belongs to the full forest precisely when $x$ or $y$ is the first center in $B$. To count its occurrences in $F_k$, we consider both endpoints and restrict to $0\le t\le T$.

If endpoint $i\in\{x,y\}$ is the first center in $B$ at time $t$, let $a_i=|A(t)\cap N(i)|$ and $P=|B|-|A(t)|$. The other endpoint is one of its $a_i$ leaves, and its number of preceding leaves is uniform on $\{0,1,\ldots,a_i-1\}$. Since $P\le |B|-a_i\le 2\Delta-a_i$, the conditional expected number of indices $1\le k\le m$ satisfying \eqref{eq:membership} is $m-P-\frac{a_i-1}{2}$. The sum over the two choices of $i$ equals
\begin{align*}
 2b_T+1+2\delta\Delta+\frac{3}{2}|A(t)|
    -\frac{1}{2}|A(t)\cap N(x)\cap N(y)|
 \ \ge\ 2b_T+1+\frac{3}{2}\delta\Delta+\frac{3}{2}|A(t)|.
\end{align*}
Integrate against $S(t)\,dt$ on $[0,T]$. Since $S$ is nonincreasing and $Tb_T\ge1$, we have $(2b_T+1)\int_0^T S(t)\,dt\ge\frac{3}{2}S(T)$. Also $S(t)\ge e^{-\beta\Delta t}$. By \eqref{eq:survival} the conditional expected number of indices is therefore at least
\begin{align*}
 \frac{3}{2}+\frac{3\delta}{2\beta}(1-e^{-\beta\Delta T})
 =\frac{3}{\beta}-o(1).
\end{align*}
The same lower bound holds after averaging over the outside times.

We now count the indices $1\le k\le\lfloor s\Delta\rfloor$. Conditional on the first center being $i$ at time $t$, let $j=\max\{0,\lfloor s\Delta\rfloor-P\}$. Since $a_i\ge\Delta-P$, a positive $j$ is at most $a_i$. Averaging over the position of the other endpoint gives $\frac{j(j+1)}{2a_i}$ indices in expectation. Let $v=\frac{P}{\Delta}$ and $d_i=1-\frac{a_i}{\Delta}$. It suffices to consider $v<s$. Each $d_i$ is at most $v$, and $d_x+d_y\le v+\delta$, since only covered vertices in $N(x)\cap N(y)$ can be counted twice. Convexity gives $\frac{1}{1-d_i}\le1+\frac{d_i}{1-v}$ for $0\le d_i\le v$. Hence
\begin{align*}
 \frac{1}{2}\left(\frac{1}{1-d_x}+\frac{1}{1-d_y}\right)\frac{\beta}{\beta-v}
 \le\frac{1}{1-v}\left(1+\frac{\delta(\beta+v)}{2(\beta-v)}\right)
 \le\frac{1+2\delta}{1-v}.
\end{align*}
The last inequality follows from $\beta\ge1$ and $v<s<\frac{3}{5}$.

With the vertex times outside $B$ still fixed, \eqref{eq:survival} gives a density of $|A(t)|S(t)$ for $\tau$. Each endpoint contributes density $S(t)$, so conditional on $\tau=t$, each endpoint is the first center with probability $1/|A(t)|$ for almost every $t$. Thus we divide the sum of the two endpoint contributions by $|A(t)|=(\beta-v)\Delta$. The quadratic term in $j(j+1)$ is bounded by $(s-v)^2\Delta^2$ and the linear term contributes $O(\Delta^{-1})$ after summation and division, since $a_i\ge(1-s)\Delta$ and $|A(t)|\ge(1-s)\Delta$ when $j>0$. Extending the upper estimate to all $t\ge0$ and averaging over the times outside $B$ gives
\begin{align*}
 \sum_{1\le k\le s\Delta}\Prob(e\in F_k)
 \le\frac{s^2(1+2\delta)}{\beta}\E[f(U_e)]+O(\Delta^{-1}).
\end{align*}
Since $0\le1-\frac{w}{s}\le1-w$ for $0\le w\le s$, we have $0\le f\le1$. Also,
\begin{align*}
 s^2\left(\frac{1+2\delta}{\beta}-\frac{1}{2}\right)
 =\frac{5s^2\delta}{2\beta}\le\frac{3\delta}{2\beta}
 =\frac{3}{\beta}-\frac{3}{2}.
\end{align*}
Subtracting the upper estimate from the lower bound for all $m$ indices proves \eqref{eq:inclusion}.
\end{proof}

\section{Extending a partial strong edge coloring}\label{sec:extension}

Let $c=1.333168$ and let $K=\lfloor c\Delta^2\rfloor$. Suppose that $X$ is not $K$-colorable. Let $\edges\subseteq E(G)$ be inclusion-minimal subject to $\chi(X[\edges])>K$. Every vertex of $X[\edges]$ has at least $K$ neighbors in $X[\edges]$, since otherwise a coloring of the other vertices would extend to it.

Fix $e=xy\in\edges$ and let $B$, $\beta$, and $\delta$ be as in Section~\ref{sec:stars}. For each $z\in V(G)\setminus B$, let
\begin{align*}
 w_z=\frac{|N(z)\cap B|}{\Delta},\qquad
 R=\frac{1}{\Delta}\sum_{z\notin B}w_z,\qquad M=\beta+R.
\end{align*}
The number of edges with an endpoint in $B$ is $\frac{M}{2}\Delta^2$. Indeed, the sum of the degrees over $B$ is $\beta\Delta^2$, and $R\Delta^2$ edges have exactly one endpoint in $B$. An edge has an endpoint in $B$ precisely when it is $e$ or conflicts with $e$. Since $e$ has at least $K$ neighbors in $X[\edges]$, we obtain $\frac{M}{2}\Delta^2\ge K+1>c\Delta^2$, so $M>2c$.

Let $C_s=\{z\notin B:w_z>s\}$ and $D_s=\{z\notin B:0<w_z\le s\}$. Let
\begin{align}
 t=\frac{1}{\Delta}\sum_{z\in C_s}(1-w_z),\qquad
 \rho=\frac{1}{\Delta}\sum_{z\in D_s}w_z,\qquad
 \kappa=\frac{130}{23},\qquad \omega_0=\frac{2607}{1987}.
 \label{eq:struct}
\end{align}
Kumar, Mohar, and Pragada \cite{KMP} proved that every family of pairwise conflicting edges in a graph of maximum degree $\Delta$ has size at most $\omega_0\Delta^2$.

Let $U=B\cup C_s$ and let $b=\frac{|\partial U|}{\Delta^2}$. For $v\in U$, let $t_v=\frac{|N(v)\setminus U|}{\Delta}$, and let
\begin{align*}
 J_B=\frac{1}{\Delta}\sum_{v\in B}t_v^2 .
\end{align*}
The edges from $B$ to $V(G)\setminus U$ are precisely the edges from $B$ to $D_s$. Thus $\sum_{v\in B}t_v=\rho\Delta$ and $0\le J_B\le\rho$.

\begin{lemma}\label{lem:extension}
If $b\le\frac{1}{85}$ and $\frac{|C_s|}{\Delta}\le\frac{27}{40}$, then
\begin{align}
 2(c-\omega_0)<(M-2c)+2\kappa
 \left(\frac{t}{2}+\frac{11}{25}\rho-\frac{3}{25}J_B\right).
 \label{eq:extension}
\end{align}
\end{lemma}

\begin{proof}
Let $n=\frac{|U|}{\Delta}$. Then $n=M+t-\rho$ and $b\le t+\rho$. Indeed, there are $\rho\Delta^2$ edges of $\partial U$ at $B$, and there are at most $t\Delta^2$ such edges at $C_s$. Let
\begin{align*}
 p=\frac{13}{10},\qquad p_0=\frac{46}{35},\qquad b_0=\frac{1}{85}.
\end{align*}
Let
\begin{align*}
 J=\frac{1}{\Delta}\sum_{v\in U}t_v^2,\qquad
 \ell_v=\frac{1}{\Delta}\sum_{u\in N(v)\cap U}t_u,\qquad
 h_{vw}=t_v+t_w\quad(vw\in E(G[U])).
\end{align*}
In particular, $\sum_{v\in U}t_v=b\Delta$. Let $\mathcal A$ consist of the edges $vw\in\edges\cap E(G[U])$ with $h_{vw}\le p$, and let $\eta\Delta^2$ be the number of remaining edges of $\edges\cap E(G[U])$. Both endpoints of each remaining edge have $t_v>p-1$. There are at most $\frac{b\Delta}{p-1}$ such vertices. Hence
\begin{align}
 \eta\le\frac{b^2}{2(p-1)^2}. \label{eq:removed}
\end{align}
Since $t_x=t_y=0$, we have $xy\in\mathcal A$. By minimality of $\edges$, fix a proper $K$-coloring of $X[\edges\setminus\mathcal A]$.

We partition $\mathcal A$ into single edges and pairs of nonconflicting edges. Let $q=\frac{p}{2}$, and let $\zeta\Delta^2$ be the number of edges in $\mathcal A$ with $h_e>q$. Each such edge forms a part by itself. Among the edges with $h_e\le q$, choose a maximal collection of pairs of nonconflicting edges, using each edge at most once. Each pair forms a part, and the unpaired edges with $h_e\le q$ form singleton parts. These unpaired edges are pairwise conflicting by maximality, so there are at most $\omega_0\Delta^2$ of them. Let $\mathcal P$ be the resulting partition. Twice the number of parts equals $|\mathcal A|$ plus the number of singleton parts. There are at most $(\zeta+\omega_0)\Delta^2$ singleton parts, and at least $\eta\Delta^2$ of the $\frac{n-b}{2}\Delta^2$ edges of $G[U]$ lie outside $\mathcal A$. Hence
\begin{align}
 \frac{|\mathcal P|}{\Delta^2}
 \le\frac{n-b}{4}+\frac{\omega_0}{2}+\frac{\zeta-\eta}{2}.
 \label{eq:parts}
\end{align}

Consider an edge $vw\in\mathcal A$. At most $h_{vw}\Delta^2$ edges are incident with a vertex in $(N(v)\cup N(w))\setminus U$. These include every conflicting edge with both endpoints outside $U$. For each remaining conflicting edge of $\partial U$, its endpoint in $U$ is adjacent to $v$ or $w$. There are at most $(\ell_v+\ell_w)\Delta^2$ such edges. For a part $S\in\mathcal P$, let
\begin{align*}
 k_S=\sum_{e\in S}h_e+
       \min\left\{b,\sum_{vw\in S}(\ell_v+\ell_w)\right\}.
\end{align*}
The fixed coloring forbids at most $(\eta+k_S)\Delta^2$ colors on $S$. Moreover, $k_S\le p+b$, since either $S$ is a singleton with $h_e\le p$ or its two edges each have $h_e\le q$. Summing $h_e$ over $E(G[U])$ gives $(b-J)\Delta^2$. The sum of $\ell_v+\ell_w$ over the same edges is at most $(b-J)\Delta^2$, since
\begin{align*}
 \frac{1}{\Delta}\sum_{v\in U}(1-t_v)\ell_v
 \le\frac{1}{\Delta}\sum_{v\in U}\ell_v
 =\frac{1}{\Delta}\sum_{u\in U}(1-t_u)t_u=b-J.
\end{align*}
Consequently $\sum_{S\in\mathcal P} k_S\le2(b-J)\Delta^2$.

We next bound $\zeta+\eta$. Assign each edge $vw\in\edges\cap E(G[U])$ with $h_{vw}>q$ to an endpoint with the larger value of $t_v$ and $t_w$, breaking ties arbitrarily. A vertex $v$ with $t_v\ge\frac{11}{20}$ receives at most $(1-t_v)\Delta$ edges, and $\frac{1-t_v}{2}\le\frac{3}{4}t_v^2$. If $t_v<\frac{11}{20}$ and $v$ receives an edge $vw$, then $t_v>\frac{q}{2}$ and $t_w>q-\frac{11}{20}=\frac{1}{10}$. There are at most $10b\Delta$ choices for $w$. Since $5b_0<\frac{3}{4}\bigl(\frac{q}{2}\bigr)^2$, the number of edges assigned to $v$, divided by $2\Delta$, is again at most $\frac{3}{4}t_v^2$. Hence
\begin{align}
 \frac{\zeta+\eta}{2}\le\frac{3}{4} J. \label{eq:assigned}
\end{align}

Process the parts in nonincreasing order of $k_S$, assigning a common color to the edges in each part. Require that distinct parts receive distinct colors. For the $j$th part let $x=\frac{j}{\Delta^2}$. The bound on $\sum_S k_S$ gives $k_S\le\frac{2(b-J)}{x}$ at this position, and the preceding parts use $j-1$ colors. Thus the number of forbidden colors is at most
\begin{align}
 \left(\eta+x+\min\left\{p+b,\frac{2(b-J)}{x}\right\}\right)\Delta^2-1.
 \label{eq:forbidden}
\end{align}
Let $\eta_0=\frac{b_0^2}{2(p-1)^2}$. For $0<x\le p_0$, the coefficient of $\Delta^2$ in \eqref{eq:forbidden} is at most
\begin{align*}
 \eta_0+\max\left\{p+b_0+\frac{2b_0}{p},\
                       p_0+\frac{2b_0}{p_0}\right\}<1.3331<c .
\end{align*}
Indeed, for $x\le\frac{2b_0}{p+b_0}$ use $k_S\le p+b_0$. On the remaining interval use convexity of $x+\frac{2b_0}{x}$ and evaluate at its endpoints.

Assume $x>p_0$. Among the first $j$ parts, at most $|C_s|\Delta$ contain an edge incident with $C_s$. Every other part consists of edges of $G[B]$. For these parts the sum of $h_e$ over all their edges is at most $\rho\Delta^2$, since it is at most $\sum_{v\in B}t_v\Delta$. Each such part has $k_S\le b+\sum_{e\in S}h_e$. By the ordering, its $k_S$ is at least the value at position $j$. As $p_0-\frac{27}{40}>\frac{7}{11}$, the value at position $j$ is at most $b+\frac{11}{7}\rho$. The sum over all parts also bounds this value by $\frac{2(b-J)}{p_0}$.

Let $\gamma=\frac{5}{24}$. Use the latter bound with weight $1-\gamma$ and the former with weight $\gamma$. By \eqref{eq:parts}, \eqref{eq:assigned}, and $x\le\frac{|\mathcal P|}{\Delta^2}$, the coefficient in the resulting bound on the number of forbidden colors is at most
\begin{align*}
 \frac{n-b}{4}+\frac{\omega_0}{2}+\frac{3}{4}J
 +(1-\gamma)\frac{2(b-J)}{p_0}
 +\gamma\left(b+\frac{11}{7}\rho\right).
\end{align*}
If this expression is at most $c$, then at most $K-1$ colors are forbidden at each step, extending the coloring to $\edges$. Therefore
\begin{align*}
\frac{n-b}{4}+\frac{\omega_0}{2}+\frac{3}{4}J
 +(1-\gamma)\frac{2(b-J)}{p_0}
 +\gamma\left(b+\frac{11}{7}\rho\right)>c.
\end{align*}
Multiplying it by $4$ and using $4\bigl((1-\gamma)\frac{2}{p_0}+\gamma\bigr)=\kappa$, we have
\begin{align*}
  4c &< n+2\omega_0+(\kappa-1)b+\frac{44\gamma}{7}\rho-(\kappa-4\gamma-3)J\\
     &\le M+2\omega_0+\kappa t+\left(\kappa-2+\frac{44\gamma}{7}\right)\rho-(\kappa-4\gamma-3)J,
\end{align*}
where the last step uses $n=M+t-\rho$ and $b\le t+\rho$. Now $\kappa-2+\frac{44\gamma}{7}\le\frac{22\kappa}{25}$ and $\kappa-4\gamma-3\ge\frac{6\kappa}{25}$. Applying these bounds and using $J\ge J_B$ gives \eqref{eq:extension} after rearranging.
\end{proof}

\section{Sampling neighbors of a fixed edge}\label{sec:sampling}

Fix $e=xy\in\edges$ and retain the notation of Sections~\ref{sec:stars} and~\ref{sec:extension}. If $z\notin B$ becomes a center before $\tau$, then all vertices in $N(z)\cap B$ are covered before $\tau$. Hence $U_e\ge w_z$. We use this observation to bound $\E[f(U_e)]$.

Let $r=\frac{2}{s}-1=\frac{59}{25}$ and $a=\frac{r}{5}=\frac{59}{125}$. Take five independent samples from $B\cup\{\ast\}$, where $\ast$ is an additional symbol. In each sample the probability of choosing any specified vertex of $B$ is $\frac{a}{\Delta}$, and the probability of choosing $\ast$ is $1-\frac{a|B|}{\Delta}$. These probabilities are nonnegative since $|B|\le2\Delta$ and $2a<1$. For $0\le w\le s$, let
\begin{align*}
 y(w)=1-aw,\qquad F(w)=1-\frac{f(w)}{y(w)^5}.
\end{align*}
Let $y=y(w)$ when $w$ is understood. To see that $F$ increases from $0$ to $1$, differentiate $\log f(w)-5\log y(w)$ on $[0,s)$. This derivative is nonpositive precisely when
\begin{align*}
 \frac{s-w}{1-w}+\frac{r(s-w)}{1-aw}\le2.
\end{align*}
Both terms decrease in $w$, and their sum at $0$ is $s(1+r)=2$.

Let $0\le\lambda\le1$. Independently of the samples, choose a threshold $H$ with $\Prob(H\le w)=\lambda F(w)$ for $0\le w\le s$ and $\Prob(H=\infty)=1-\lambda$. Choose the samples and the threshold independently of all randomness used to construct the forest. For $D'\subseteq D_s$, let $\selected$ consist of the vertices $z\in D'$ for which $H\le w_z$ or at least one sample is in $N(z)\cap B$. Let
\begin{align}
 Z=2+\frac{|C_s|}{\Delta}=M+\delta-\rho+t,\qquad
 W=\frac{|\selected|}{\Delta},\qquad \mu=\E W . \label{eq:Z}
\end{align}
In particular $Z\ge2+t$, since $t=\frac{1}{\Delta}\sum_{z\in C_s}(1-w_z)$.

\begin{lemma}\label{lem:early}
For every $D'\subseteq D_s$ and every $\lambda\in[0,1]$,
\begin{align}
 \Psi_e\le\frac{1}{Z}+\frac{t}{2Z^2}
  -\frac{1}{Z}\E\left[\frac{1}{\Delta}
       \sum_{z\in\selected}\frac{1}{Z+W+1-w_z}\right].
 \label{eq:early}
\end{align}
\end{lemma}
\begin{proof}
For fixed $\selected$, let $Q(\selected)$ be the probability that a vertex in $C_s\cup\selected$ becomes a center before $\tau$. Condition now on all the vertex times, and let $u=U_e$. If $u<s$, no vertex of $C_s$ can have been a center before $\tau$. If also $H>u$, any earlier center in $\selected$ must have a sampled neighbor in $B$, and that neighbor must have been covered before $\tau$. Thus the probability that $H>u$ and the samples avoid the $u\Delta$ covered vertices, namely $(1-au)^5(1-\lambda F(u))$, is a lower bound on the conditional probability that there is no such center. Since $\lambda\le1$, this product is at least $(1-au)^5(1-F(u))=f(u)$. If $u\ge s$, then $f(u)=0$. Averaging gives $\Psi_e\le\frac{1}{2}(1-\E[Q(\selected)])$.

Adjoin $2\Delta-|B|$ isolated vertices with independent exponential times of mean $1$, and let $B^*$ be their union with $B$. Conditional on $\selected$, consider the following events.
\begin{enumerate}
\item[(i)] For $z\in C_s$, the earliest time in $B^*\cup C_s\cup N(z)$ belongs to $z$.
\item[(ii)] For $z\in\selected$, the earliest time in $B^*\cup C_s\cup\selected\cup N(z)$ belongs to $z$, and the earliest time in $B^*\cup C_s$ belongs to a vertex of $B^*$.
\end{enumerate}
In each event $z$ precedes all its neighbors and every vertex of $B$, so it becomes a center before $\tau$. Events for distinct $z$ in the same family are disjoint. The two families are disjoint since the earliest vertex in $B^*\cup C_s$ belongs to $C_s$ in (i) and to $B^*$ in (ii). Conditional on the first requirement in (ii), the second holds with probability $\frac{2}{Z}$, by symmetry of the remaining times. Let $d_z=1-w_z$. Exactly $d_z\Delta$ neighbors of $z$ lie outside $B$. The sizes of the two sets in which $z$ must be first are therefore at most $(Z+d_z)\Delta$ and $(Z+W+d_z)\Delta$, respectively. It follows that
\begin{align*}
 Q(\selected)\ge
   \frac{1}{\Delta}\sum_{z\in C_s}\frac{1}{Z+d_z}
   +\frac{2}{Z\Delta}\sum_{z\in\selected}\frac{1}{Z+W+d_z}.
\end{align*}
In the first sum use $\frac{1}{Z+d_z}\ge\frac{1}{Z}-\frac{d_z}{Z^2}$, together with $|C_s|=(Z-2)\Delta$ and $\sum_{z\in C_s}d_z=t\Delta$. Substitution in the bound on $\Psi_e$ gives \eqref{eq:early}.
\end{proof}

\subsection{Covariance estimates}

Let $\nu$ be the finite measure on $(0,s]$ that assigns mass $\frac{w_z}{\Delta}$ at $w_z$ for each $z\in D'$. Equivalently, for every function $\phi$ on $[0,s]$,
\begin{align}
 \int\phi(w)\,d\nu(w)=\frac{1}{\Delta}\sum_{z\in D'}w_z\phi(w_z).
 \label{eq:measure}
\end{align}
Let $\sigma=\nu((0,s])$ be its total mass. In particular, $\sigma=\rho$ when $D'=D_s$. We first bound the probability that two vertices are selected by the same threshold. The estimates needed for this purpose are
\begin{align}
 F(w)\le4w^2,\qquad F(w)\le(2+7w)w^2
 \qquad(0\le w\le s). \label{eq:Fupper}
\end{align}
For the first estimate, let $v=\frac{w}{s}$. The inequality $\frac{1}{1-x}\ge e^x$ for $0\le x<1$ gives
\begin{align*}
 1-F(w)\ge(1-v)^2e^{(1+5a)w}=(1-v)^2e^{2v}.
\end{align*}
Since $(1-x)e^{2x}\le\frac{e}{2}$ on $[0,1]$,
\begin{align*}
 1-(1-v)^2e^{2v}
  =\int_0^v 2x(1-x)e^{2x}\,dx\le\frac{e}{2}v^2.
\end{align*}
Since $\frac{\exp(1)}{2s^2}<\frac{11}{8s^2}<4$, the first estimate in \eqref{eq:Fupper} follows. For the second estimate, assume first that $w\le\frac{s}{2}$. In the expansion of $-\log(1-F(w))$, the linear coefficient is zero since $\frac{2}{s}=1+5a$. Its quadratic coefficient is $\frac{1}{s^2}-\frac{1}{2}-\frac{5a^2}{2}<2$, and the sum of the terms of degree at least $3$ is at most
\begin{align*}
 \sum_{j\ge3}\frac{2}{j}\left(\frac{w}{s}\right)^j
 \le\frac{4w^3}{3s^3}\le7w^3.
\end{align*}
Thus $F(w)\le-\log(1-F(w))\le(2+7w)w^2$. For $\frac{s}{2}\le w\le s$ we have $2+7w>4$, so the first estimate implies the second.

For $z\in D'$, let $I_z$ be the indicator of the event $z\in\selected$. For $0<w\le s$, let
\begin{align}
 h_\lambda(w)=(1-\lambda)y(w)^5+\lambda f(w),\qquad
 g_\lambda(w)=\frac{1-h_\lambda(w)}{w}. \label{eq:marginals}
\end{align}
Let $h_\lambda(0)=1$ and $g_\lambda(0)=r$, their continuous extensions at $0$. For $w=w_z$, the probability that all five samples avoid $N(z)\cap B$ is $y(w)^5$. The probability that also $H>w$ equals $y(w)^5(1-\lambda F(w))=h_\lambda(w)$. Consequently
\begin{align}
 \Prob(I_z=1)=w_zg_\lambda(w_z),\qquad
 \mu=\int g_\lambda(w)\,d\nu(w). \label{eq:mean}
\end{align}

\begin{lemma}\label{lem:covariance}
Let $D'\subseteq D_s$ and $\lambda\in[0,1]$. Then
\begin{align}
 \frac{\Cov(W,I_z)}{w}
 &\le r h_\lambda(w)+\lambda(2+7w)\sigma y(w)^5
          \qquad (z\in D',\ w=w_z), \label{eq:cov}\\
 \Var(W)&\le
 \int\bigl(r h_\lambda(w)+4\lambda\sigma y(w)^{10}\bigr)\,d\nu(w).
 \label{eq:variance}
\end{align}
If $D'=D_s$ and $\lambda=1$, let $\bar t_z=\frac{1}{|N(z)\cap B|}\sum_{v\in N(z)\cap B}t_v$ for $z\in D_s$. Then
\begin{align}
 \frac{\Cov(W,I_z)}{w_z}
 \le f(w_z)\bigl(r\bar t_z+(2+7w_z)\rho\bigr).
 \label{eq:localcov}
\end{align}
\end{lemma}

\begin{proof}
First condition on $H$. If $H\le w$, then $I_z=1$ and the conditional covariance is zero. Assume $H>w$. A sample is in $N(z)\cap B$ with probability $aw$, and at least one of the five samples is in this set with probability $\pi=1-y(w)^5$. To bound $\E[W\mid I_z=1,H]$, couple the five samples with a second vector having their conditional distribution given $I_z=1$. If the original vector already contains a neighbor of $z$, keep it. Otherwise let $k$ have the binomial distribution with parameters $5$ and $aw$, conditioned on being positive. Choose $k$ coordinates uniformly and replace their values by independent samples conditional on belonging to $N(z)\cap B$. The retained coordinates have the conditional distribution outside $N(z)\cap B$, so the resulting vector has the required distribution.

A replacement can add at most $\Delta$ vertices to $\selected$, so the increase in $W$ is at most $1$. The expected number of replacements is $\frac{rwy(w)^5}{\pi}$, since a replacement is needed with probability $y(w)^5$ and $\E[k]=\frac{5aw}{\pi}$. Since
\begin{align*}
 \Cov(W,I_z\mid H)
 =\pi\bigl(\E[W\mid I_z=1,H]-\E[W\mid H]\bigr)
 \qquad(H>w),
\end{align*}
this covariance is at most $rwy(w)^5$. Averaging over $H$ gives $\E[\Cov(W,I_z\mid H)]\le rw h_\lambda(w)$.

It remains to bound the covariance of the two conditional means. For $v\in[0,s]$, let $J_v$ be the indicator of $H\le v$. By \eqref{eq:Fupper}, for $v,w\in[0,s]$,
\begin{align*}
 \Cov(J_v,J_w)\le\lambda\min\{F(v),F(w)\}
 \le\lambda vw\min\{4,2+7w\}.
\end{align*}
The last inequality follows by applying both bounds to $\min\{v,w\}$. Since $\E[I_z\mid H]=1-y(w)^5+y(w)^5J_w$ and $W=\frac{1}{\Delta}\sum_{z'\in D'}I_{z'}$, we obtain
\begin{align*}
 \Cov\bigl(\E[W\mid H],\E[I_z\mid H]\bigr)
 =\frac{y(w)^5}{\Delta}\sum_{z'\in D'}y(w_{z'})^5
                                  \Cov(J_{w_{z'}},J_w).
\end{align*}
The bound with $2+7w$, together with $y(w_{z'})^5\le1$, gives \eqref{eq:cov} by the law of total covariance. To bound $\Var(W)$, sum $\frac{1}{\Delta}\Cov(W,I_z)$ over $z\in D'$. Using the bound with $4$ and retaining both factors of $y^5$, the contribution from the covariances of the conditional means is at most
\begin{align*}
 4\lambda\left(\int y(w)^5\,d\nu(w)\right)^2
 \le4\lambda\sigma\int y(w)^{10}\,d\nu(w),
\end{align*}
by the Cauchy--Schwarz inequality. The expected conditional covariances contribute at most $\int r h_\lambda(w)\,d\nu(w)$, which gives \eqref{eq:variance}.

For \eqref{eq:localcov}, a replacement at $v\in N(z)\cap B$ adds at most $t_v\Delta$ vertices of $D_s$. Its expected increase in $W$ is therefore at most $\bar t_z$. The expected conditional covariance is then at most $rw f(w)\bar t_z$. Also, for $\lambda=1$,
\begin{align*}
 \Cov(J_v,J_w)
 =F(\min\{v,w\})\bigl(1-F(\max\{v,w\})\bigr)
 \le (2+7w)vw(1-F(w)).
\end{align*}
Since $y(w)^5(1-F(w))=f(w)$, the covariance of the conditional means is at most $(2+7w)\rho w f(w)$. Adding the two bounds proves \eqref{eq:localcov}.
\end{proof}

\section{Proof of Theorem~\ref{thm:main}}\label{sec:conclusion}

Let $c$ and $\edges$ be as in Section~\ref{sec:extension}, and let
\begin{align}
 \varepsilon=\frac{187}{50000},\qquad C=2c+\varepsilon .
 \label{eq:C}
\end{align}
Here $C<2.671$ and $c-\omega_0>\kappa\varepsilon$, since $\frac{2607}{1987}+\frac{130}{23}\cdot\frac{187}{50000}<1.333168$. We prove that
\begin{align}
 \Psi_e\le\frac{1}{C}\qquad\text{for every }e\in\edges.
 \label{eq:goal}
\end{align}
Fix $e\in\edges$. The choices of $D'$ and $\lambda$ in Lemma~\ref{lem:early} may depend on $e$, since the lemma bounds $\Psi_e$ for every such choice.

\subsection{\texorpdfstring{The case $\rho\le\frac{1}{5}$}{The case of rho at most one fifth}}
Let $D'=D_s$ and $\lambda=1$, so $\sigma=\rho$. Let $g=g_1$. From \eqref{eq:f} and \eqref{eq:marginals},
\begin{align}
 g(w)=r-\frac{(1-s)^2 w}{s^2(1-w)},\qquad
 (1-w)g(w)=r-\frac{w}{s^2},\qquad
 g(0)=r,\quad g(s)=\frac{1}{s}. \label{eq:g}
\end{align}
In particular, $g$ is concave and $\mu\le r\rho$. Since $f(w)\le y^5$, we have $g(w)\ge\frac{1-y^5}{w}=a(1+y+\cdots+y^4)\ge r y^5$ for $w>0$. Also $\frac{rf(w)}{g(w)}\le1-\frac{w}{s}$ by \eqref{eq:g} and $r\ge\frac{1}{s}$. For $z\in D'$ with $w=w_z$, \eqref{eq:cov} gives
\begin{align}
 \E[W\mid I_z=1]=\mu+\frac{\Cov(W,I_z)}{wg(w)}
 \le r\rho+1-\frac{w}{s}+\frac{(2+7w)\rho}{r}. \label{eq:conditional}
\end{align}

Let $Z_\rho=2c-\rho$. For $0\le w\le s$, let
\begin{align*}
 D_\rho(w)=2-w-\frac{w}{s}
                  +\left(r+\frac{2+7w}{r}\right)\rho,\qquad
 \Lambda(\rho)=\min_{w\in\{0,s\}}
       \frac{Z_\rho g(w)}{Z_\rho+D_\rho(w)}.
\end{align*}
Since $w\le s$, we have $D_\rho(w)\ge1-s>0$. Jensen's inequality conditional on $I_z=1$, followed by \eqref{eq:conditional}, gives
\begin{align}
 Z\,\E\left[\frac{1}{\Delta}\sum_{z\in\selected}\frac{1}{Z+W+1-w_z}\right]
 \ge\int\frac{Zg(w)}{Z+D_\rho(w)}\,d\nu(w)
 \ge\rho\Lambda(\rho). \label{eq:small}
\end{align}
For the last inequality, $Z\ge Z_\rho$ by \eqref{eq:Z}, and the integrand increases with $Z$. At $Z=Z_\rho$, the numerator is concave in $w$ and the positive denominator is affine. Subtracting $\Lambda(\rho)$ times the denominator from the numerator gives a concave function that is nonnegative at $0$ and $s$, and hence on all of $[0,s]$.

Combine \eqref{eq:early} and \eqref{eq:small}. The inequality $\frac{1}{Z}-\frac{v}{Z^2}\le\frac{1}{Z+v}$, with $v=\rho\Lambda(\rho)-\frac{t}{2}$, gives
\begin{align}
 \Psi_e\le
 \frac{1}{M+\frac{t}{2}+(\Lambda(\rho)-1)\rho}. \label{eq:smallbound}
\end{align}
We used \eqref{eq:Z} and $\delta\ge0$ in the denominator. The denominators are positive since $Z\ge2+t$, $M>2c$, and $\rho\le\frac{1}{5}$.

First assume $\rho\le\frac{1}{80}$. By \eqref{eq:localcov}, $\mu\le r\rho$, and $\frac{rf(w)}{g(w)}\le1-\frac{w}{s}$, we have
\begin{align*}
 \E[W\mid I_z=1]\le r\rho+
 \left(1-\frac{w}{s}\right)\left(\bar t_z+\frac{(2+7s)\rho}{r}\right).
\end{align*}
Let $x=1-\bar t_z$. For $0\le w\le s$ let
\begin{align*}
 L_x(w)=1-w+r\rho+
       \left(1-\frac{w}{s}\right)\left(1-x+\frac{(2+7s)\rho}{r}\right).
\end{align*}
We claim that
\begin{align}
 \frac{Zg(w)}{Z+L_x(w)}\ge\frac{33}{25}+\frac{3x}{25}
 \qquad(0\le x\le1,\ 0\le w\le s). \label{eq:endpoints}
\end{align}
For fixed $x$, the numerator is concave and the positive denominator is affine in $w$, so it suffices to check $0$ and $s$. Let $z_0=\frac{53}{20}$. We have $Z\ge 2c-\frac{1}{80}>z_0$ and $r+\frac{2+7s}{r}<5$. At $w=0$ the quotient is therefore at least $\frac{z_0r}{z_0+2+\frac{1}{16}-x}$. At $x=0$ this exceeds $\frac{33}{25}$, and its derivative on $[0,1]$ is at least $\frac{z_0r}{(z_0+2+\frac{1}{16})^2}>\frac{3}{25}$. At $w=s$ the quotient is at least $\frac{z_0}{s(z_0+1-s+\frac{r}{80})}>\frac{36}{25}$. This proves \eqref{eq:endpoints}.

Each $v\in B$ has $t_v\Delta$ neighbors in $D_s$. Counting incidences between $B$ and $D_s$ gives $\frac{1}{\Delta}\sum_{z\in D_s}w_z\bar t_z=J_B$. Apply Jensen's inequality conditional on $I_z=1$ as in \eqref{eq:small}, using \eqref{eq:endpoints}. The right side of \eqref{eq:small} can now be replaced by $\frac{36}{25}\rho-\frac{3}{25}J_B$. Retaining $\delta$ in \eqref{eq:Z}, we obtain
\begin{align}
 \Psi_e\le
 \frac{1}{M+\delta+\frac{t}{2}+\frac{11}{25}\rho-\frac{3}{25}J_B}.
 \label{eq:smallnew}
\end{align}
Suppose its denominator is less than $C$. Since $M>2c$ and $J_B\le\rho$, we have $\frac{t}{2}+\frac{8}{25}\rho<\varepsilon$. Thus $b\le t+\rho<\frac{25}{8}\varepsilon<\frac{1}{85}$. Also, $Z<C+\frac{t}{2}<2c+2\varepsilon<2+\frac{27}{40}$. Lemma~\ref{lem:extension} now gives
\begin{align*}
 (M-2c)+\delta+\frac{t}{2}+\frac{11}{25}\rho-\frac{3}{25}J_B
 > \frac{c-\omega_0}{\kappa}>\varepsilon,
\end{align*}
a contradiction. This proves \eqref{eq:goal} for $\rho\le\frac{1}{80}$.

For $\frac{1}{80}<\rho\le\frac{1}{5}$, we use \eqref{eq:smallbound}. Direct substitution at $w=0$ and $w=s$ gives $\Lambda(\frac{1}{80})>\frac{4}{3}$ and $\Lambda(\frac{1}{5})>\frac{21}{20}$. The function $\rho(\Lambda(\rho)-1)$ is concave on this interval. Indeed, it is the minimum of two functions of the form $\frac{k\rho(2c-\rho)}{u+v\rho}-\rho$, where $k,u>0$ and $v\ge0$. Each is concave because $\frac{\rho}{u+v\rho}$ is concave and $\frac{\rho^2}{u+v\rho}$ is convex. At both endpoints $\rho(\Lambda(\rho)-1)>\varepsilon$, so \eqref{eq:smallbound} gives \eqref{eq:goal}.

\subsection{\texorpdfstring{The case $\rho>\frac{1}{5}$}{The case of rho greater than one fifth}}
Let $\lambda=\frac{3}{10}$. If $\rho\le\frac{2}{3}$, let $D'=D_s$. Otherwise, order the vertices of $D_s$ arbitrarily and let $D'$ consist of the longest initial segment for which $\sum_{z\in D'}w_z\le \frac{2\Delta}{3}$. In the latter case each vertex contributes at most $s$, so
\begin{align*}
 \frac{2}{3}-\frac{s}{\Delta}\le\sigma\le\frac{2}{3}.
\end{align*}
In both cases $\sigma\le\frac{2}{3}$, and $\mu>0$ for sufficiently large $\Delta$.

Let $V=\Var(W)+\int (1-w)g_\lambda(w)\,d\nu(w)$. By the Cauchy--Schwarz inequality applied to the sum over $z$ and the expectation in \eqref{eq:early},
\begin{align*}
 \E\left[\frac{1}{\Delta}\sum_{z\in\selected}
         \frac{1}{Z+W+1-w_z}\right]
 \ge\frac{\mu^2}{Z\mu+\mu^2+V}.
\end{align*}
Indeed, $\frac{1}{\Delta}\sum_{z\in D'}I_z=W$ has expectation $\mu$. The denominator on the right is the expectation of $\frac{1}{\Delta}\sum_{z\in D'}I_z(Z+W+1-w_z)$, since the term involving $W$ contributes $\E[W^2]=\mu^2+\Var(W)$. Let $E=\frac{Z\mu^2}{Z\mu+V}$. Substitution in \eqref{eq:early} and expansion of a square give
\begin{align}
 \Psi_e\le\frac{1}{Z+E}+\frac{t}{2Z^2},\qquad
 E\ge(2\alpha-\alpha^2)\mu-\frac{\alpha^2 V}{Z}
 \quad\text{for all real }\alpha. \label{eq:large}
\end{align}
For the second inequality one may multiply by $\mu+\frac{V}{Z}$ and use $\bigl(\mu-\alpha(\mu+\frac{V}{Z})\bigr)^2\ge0$.

Let $\alpha=\frac{4}{7}$. Then $2\alpha-\alpha^2=\frac{40}{49}$ and $\frac{\alpha^2}{2}=\frac{8}{49}$. Using $Z\ge2$, $\sigma\le\frac{2}{3}$, and \eqref{eq:variance} in \eqref{eq:large} gives $E\ge\int\Phi(w)\,d\nu(w)$, where
\begin{align}
 \Phi(w)=\frac{8}{49}\left((4+w)g_\lambda(w)-r h_\lambda(w)
                                  -\frac{4}{5}y(w)^{10}\right).
 \label{eq:Phi}
\end{align}

We claim that $\Phi$ is concave on $[0,s]$. By \eqref{eq:marginals}, $(4+w)g_\lambda(w)-rh_\lambda(w)$ is affine in $\lambda$. At $\lambda=1$, equation~\eqref{eq:g} shows that $5g_1(w)$ is concave and $(1-w)g_1(w)$ is affine. Their difference $(4+w)g_1(w)$ is therefore concave. The term $-r h_1=-r f$ is also concave, since $f''(w)=\frac{2(1-s)^2}{s^2(1-w)^3}$ on $[0,s)$ and $f$ is continuous at $s$. For $\lambda=0$, let $y=1-aw$. Since $g_0=a(1+y+\cdots+y^4)$ and $h_0=y^5$, we have
\begin{align*}
 (4+w)g_0(w)-r h_0(w)
 =1+4a+4a(y+y^2+y^3+y^4)-(1+r)y^5.
\end{align*}
On $1-as=\frac{151}{210}\le y\le1$ we have $y>\frac{5}{7}$, so $\frac{2}{y^3}+\frac{6}{y^2}+\frac{12}{y}<35$. The second derivative of this polynomial, divided by $y^3$, is
\begin{align*}
 4a\left(\frac{2}{y^3}+\frac{6}{y^2}+\frac{12}{y}\right)
          -20(1+r)<140a-20(1+r)=8r-20<0.
\end{align*}
Since $y$ is affine in $w$, the polynomial is concave in $w$. The remaining term in \eqref{eq:Phi} is a negative multiple of $y^{10}$, which proves the claim.

It remains to check the endpoints. At $0$ we have $g_\lambda(0)=r$ and $h_\lambda(0)=1$, so
\begin{align*}
 \Phi(0)=\frac{8}{49}\left(3r-\frac{4}{5}\right)
        =\frac{1256}{1225}>\frac{51}{50}.
\end{align*}
At $s$, the inequality $y(s)^5=(\frac{151}{210})^5<\frac{1}{5}$ gives $h_\lambda(s)<\frac{7}{50}$ and $g_\lambda(s)>\frac{43}{50s}$. Therefore
\begin{align*}
 \Phi(s)>
 \frac{8}{49}\left(\frac{43(4+s)}{50s}
                        -\frac{7r}{50}-\frac{4}{125}\right)
 =\frac{31384}{30625}>\frac{51}{50}.
\end{align*}
Concavity gives $E\ge\frac{51}{50}\sigma$.

If $\frac{1}{5}<\rho\le\frac{2}{3}$, then $\sigma=\rho$ and $Z+E\ge M+t+\frac{\rho}{50}>C+t$, since $\frac{\rho}{50}>\frac{1}{250}>\varepsilon$. If $\rho>\frac{2}{3}$, then $Z\ge2+t$ and $E\ge\frac{51}{50}(\frac{2}{3}-\frac{s}{\Delta}) =0.68-O(\Delta^{-1})$. Since $C<2.671$, again $Z+E\ge C+t$ for sufficiently large $\Delta$. In either case, $C<2.671$ and $Z\ge2+t$ give $C(C+t)\le2(2+t)^2\le2Z^2$, and hence
\begin{align*}
 \frac{1}{C+t}+\frac{t}{2Z^2}\le\frac{1}{C}.
\end{align*}
Together with \eqref{eq:large}, this proves \eqref{eq:goal}.

\begin{proof}[Completion of the proof of Theorem~\ref{thm:main}]
Let $I=\{k\in\mathbb Z:s\Delta<k\le m\}$. Since $m=2\Delta+O(\frac{\Delta}{\log\Delta})$, we have $m\le3\Delta$ for sufficiently large $\Delta$. By Lemma~\ref{lem:inclusion} and \eqref{eq:goal}, for every $e\in\edges$,
\begin{align*}
 \sum_{k\in I}\Prob(e\in F_k)
 \ge\frac{3}{2}-\frac{s^2}{C}-o(1),\qquad
 \sum_{k\in I} k=\left(2-\frac{s^2}{2}+o(1)\right)\Delta^2 .
\end{align*}
Lemma~\ref{lem:transfer} therefore gives
\begin{align}
 \frac{\chi(X[\edges])}{\Delta^2}
 \le\frac{(4-s^2)C}{3C-2s^2}+o(1). \label{eq:ratio}
\end{align}
The constant in \eqref{eq:ratio} is less than $c$ precisely when $s^2\varepsilon>(4-3c)C$. Indeed, $C=2c+\varepsilon$ and $3C-2s^2>0$. With our choices,
\begin{align*}
 s^2\varepsilon=\frac{187}{141120}
 >\frac{31}{62500}\cdot\frac{2671}{1000}
 >(4-3c)C .
\end{align*}
Thus $\chi(X[\edges])\le\lfloor c\Delta^2\rfloor$ for sufficiently large $\Delta$, contrary to the choice of $\edges$.
\end{proof}

\section{An application to the Ore-degree}\label{sec:ore}
Throughout this section, let $G$ be a graph of Ore-degree $\theta$. All occurrences of $o(1)$ are uniform in $G$ and in its edges as $\theta\to\infty$. To prove Theorem~\ref{thm:ore}, we first estimate the number of subforests containing a given edge. We use Theorem~\ref{thm:main} to color edges in a family of induced subgraphs and assign the remaining edges to the subforests.

\subsection{Edge inclusion probabilities}
In the forest construction of Section~\ref{sec:stars}, let $D=\theta$, so that $T=\frac{\log\theta}{\theta}$. Let $b_T=\lceil\frac{1}{T}\rceil$ and $m=\theta+b_T$. We use all indices $1\le k\le m$. For an edge $e=xy$, let
\begin{align*}
 B=N(x)\cup N(y),\qquad
 h_e=1-\frac{d(x)+d(y)}{\theta},\qquad
 R_e=\frac{|\partial B|}{\theta^2}.
\end{align*}
For $0\le r<1$, let
\begin{align}
 J(r)=\int_0^\infty \exp\!\left(-v+r(v-1+e^{-v})\right)\,dv.
 \label{eq:J}
\end{align}

\begin{lemma}\label{lem:mass}
Let $0\le r<1$ be fixed. If $R_e\ge r$, then
\begin{align}
 \sum_{k=1}^{m}\Prob(e\in F_k)\ge \frac{3}{2}+2h_eJ(r)-o(1).
 \label{eq:mass}
\end{align}
\end{lemma}
\begin{proof}
As in the proof of Lemma~\ref{lem:inclusion}, condition on the times outside $B$. For $z\in B$, let $s_z$ be the first time a neighbor of $z$ is chosen as a center in $G-B$, with $s_z=\infty$ if no such neighbor is chosen. Let $A(t)=\{z\in B:s_z>t\}$ and let $S(t)$ be the conditional probability that no center of $B$ has been chosen by time $t$. Equation~\eqref{eq:survival} applies for every graph. In particular, $-S'(t)=|A(t)|S(t)$ almost everywhere, and the conditional density for each specified endpoint to be the first center in $B$ at time $t$ equals $S(t)$.

If the first center is $i\in\{x,y\}$ at time $t\le T$, let $a_i=|A(t)\cap N(i)|$ and $P=|B|-|A(t)|$. The other endpoint is a uniformly ordered leaf among $a_i$ leaves. The expected number of indices $k$ with $e\in F_k$ is $m-P-\frac{a_i-1}{2}$, since $P+a_i\le |B|\le\theta$. Let $I=N(x)\cap N(y)$. Summing over the two possible centers gives
\begin{align*}
 2b_T+1+\frac{3}{2}|A(t)|+2(\theta-|B|)
       -\frac{1}{2}|A(t)\cap I|
 \ \ge\ 2b_T+\frac{3}{2}|A(t)|+2h_e\theta ,
\end{align*}
where $\theta-|B|=h_e\theta+|I|$. Since $S$ is nonincreasing and $Tb_T\ge1$, we have $2b_T\int_0^T S(t)\,dt\ge2S(T)$. Integrating against $S(t)\,dt$ and using~\eqref{eq:survival} gives
\begin{align}
 \sum_{k=1}^{m}\Prob(e\in F_k)
 \ge \frac{3}{2}+2h_e\theta\int_0^T \E S(t)\,dt .
 \label{eq:allranks}
\end{align}

For $z\in B$, let $k_z=|N(z)\setminus B|$. For each $w\in N(z)\setminus B$, the vertex $w$ becomes a center in $G-B$ by time $t$ if it is the earliest vertex of $(N(z)\cup N(w))\setminus B$ and its time is at most $t$. These events are disjoint as $w$ varies. There are at most $k_z+d(w)\le d(z)+d(w)\le\theta$ vertices in this union. Thus
\begin{align*}
 \Prob(s_z\le t)\ge \frac{k_z}{\theta}(1-e^{-\theta t}).
\end{align*}
Integrating this inequality from $0$ to $t$ and summing over $z$ gives $\sum_{z\in B}\E(t-s_z)_+\ge R_e(\theta t-1+e^{-\theta t})$, where $x_+=\max\{x,0\}$. By~\eqref{eq:survival}, Jensen's inequality, and $|B|\le\theta$,
\begin{align*}
 \E S(t)\ge
 \exp\!\left(-\theta t+r(\theta t-1+e^{-\theta t})\right).
\end{align*}
The change of variable $v=\theta t$ and $\theta T=\log\theta$ give $\theta\int_0^T\E S(t)\,dt\ge J(r)-o(1)$. Indeed, the integrand in~\eqref{eq:J} is at most $e^{-(1-r)v}$. Substituting in~\eqref{eq:allranks} gives~\eqref{eq:mass}.
\end{proof}

Let $\ell=\lceil\sqrt\theta\rceil$. For any $\edges\subseteq E(G)$ on which $R_e\ge r$, Lemmas~\ref{lem:forestcopies} and~\ref{lem:mass} give $\ell$ ordered subforests of each index $1\le k\le m$ such that each $e\in\edges$ occurs in at least
\begin{align}
 \ell\left(\frac{3}{2}+2h_eJ(r)-o(1)\right)
 \label{eq:copies}
\end{align}
of them. Taking $r=0$ and applying Lemma~\ref{lem:transfer} with $m_0=\frac{3}{2}$ gives $\sci(G)\le(\frac{1}{3}+o(1))\theta^2$.

\subsection{Induced subgraphs of bounded maximum degree}\label{sec:plane}
Let $0<t\le\frac{1}{3}$ be fixed, and let $u=t^2$. Let $q$ be a power of $2$ with $\theta^{\frac{1}{4}}\le q<2\theta^{\frac{1}{4}}$. Consider the projective plane over the field of order $q$. Its $N=q^2+q+1$ points and $N$ lines are the one- and two-dimensional subspaces of a three-dimensional vector space over this field. Every line has $q+1$ points, every point lies on $q+1$ lines, and two distinct lines meet in exactly one point.

Independently for each vertex $v$, choose a set of points $S_v$ as follows. Let $a_v=\frac{d(v)}{\theta}$ and $p_v=\min\{2,\frac{t}{1-a_v}\}$. Since $d(v)<\theta$, the denominator is positive. If $p_v\le1$, choose a uniform line and a uniform $\lfloor p_v(q+1)\rfloor$-subset of its points. If $p_v>1$, choose two distinct uniform lines in order, take all points of the first, and add a uniform $\lfloor(p_v-1)(q+1)\rfloor$-subset of the second. For a point $j$, let $V_j=\{v:j\in S_v\}$. Call an edge $xy$ \emph{covered by a point} if $S_x\cap S_y\ne\varnothing$.

\begin{lemma}\label{lem:points}
For every $v$ and every point $j$, the expected number of neighbors of $v$ in $V_j$ is at most $D_q=\frac{t\theta(q+1)}{N}$. For every edge $e=xy$, conditional on the choice at either specified endpoint,
\begin{align}
 \Prob(e\text{ is covered by a point})
 \ge \frac{4u}{(1+h_e)^2}-O(q^{-1}).
 \label{eq:point}
\end{align}
\end{lemma}
\begin{proof}
For a neighbor $w$ of $v$, $\Prob(j\in S_w)\le\frac{q+1}{N}p_w$ and $p_w\le\frac{t\theta}{\theta-d(w)}\le\frac{t\theta}{d(v)}$. Summing proves the degree bound.

Let $a=\max\{a_x,a_y\}$, $b'=\min\{a_x,a_y\}$, and $h=h_e$. Thus $a+b'=1-h$. If both vertices choose one line, then conditional on either choice, two distinct lines meet at a uniform point of the fixed line. The probability of coincident lines is $\frac{1}{N}$. Allowing also for the two integer parts, the coverage probability is at least
\begin{align*}
 \frac{t^2}{(1-a)(1-b')}-O(q^{-1})
 \ge \frac{4u}{(1+h)^2}-O(q^{-1}).
\end{align*}

If the vertex with degree ratio $a$ chooses two lines, then $a>1-t$. The other has ratio $b'\le t$ and chooses one line. Let $p=\frac{t}{1-b'}\le\frac{1}{2}$ and $s=\min\{1,\frac{t}{1-a}-1\}$. Conditional on the choice at either endpoint, the coverage probability is at least
\begin{align}
 p\bigl(1+s(1-p)\bigr)-O(q^{-1}). \label{eq:two}
\end{align}
Fix the marked set at the endpoint that chooses one line. Before conditioning the two lines at the other endpoint to be distinct, the first line meets the fixed set with probability $p+O(q^{-1})$. Independently, the marked subset of the second line meets the fixed set with probability $ps+O(q^{-1})$. Conditioning the lines to be distinct changes the probability by $O(N^{-1})$. Conversely, fix the two lines and their marked points. With probability $1-O(q^{-1})$ the random line avoids their intersection. Its two intersections are then a uniform pair from the $q$ remaining points of each fixed line, since each such pair determines a distinct line. The second intersection is marked with probability $s+O(q^{-1})$. For two specified distinct points on the random line, a uniform $\lfloor p(q+1)\rfloor$-subset contains the first with probability $p+O(q^{-1})$, and contains the second while omitting the first with probability $p(1-p)+O(q^{-1})$. This proves~\eqref{eq:two}.

If $s=1$, then $p(2-p)\ge t(2-t)\ge4t^2$. Otherwise the main term in~\eqref{eq:two} is at least $\frac{t}{2(a+h)}(1+\frac{t}{1-a})$, since $p\le\frac{1}{2}$. For $a\ge\frac{1}{2}$ we have $a(1+h)^2\ge a+h$. Also
\begin{align*}
 1+\frac{t}{1-a}-8ta
 =1-8t+t\left(\frac{1}{1-a}+8(1-a)\right)
 \ge 1-(8-4\sqrt{2})t>0.
\end{align*}
These inequalities yield~\eqref{eq:point}.
\end{proof}

\subsection{Coloring the remaining edges}\label{sec:combine}
Let $c=1.333168$, the coefficient in Theorem~\ref{thm:main}, and let $\edges\subseteq E(G)$. Assume that $R_e\ge r$ for every $e\in\edges$. Let $0<u\le\frac{1}{9}$ and take $t=\sqrt u$ in the construction in Section~\ref{sec:plane}. Let $\alpha_0=\frac{2}{3}(1-4u)$, and choose $\xi\ge0$ such that $8u-2\alpha_0J(r)\le\xi$. For $0\le h\le1$,
\begin{align*}
 1-\frac{1}{(1+h)^2}
 =2h-\frac{3+2h}{(1+h)^2}h^2
 \le 2h-\frac{5}{4}h^2,
\end{align*}
since $4(3+2h)-5(1+h)^2=(1-h)(7+5h)\ge0$. It follows that
\begin{align*}
 1-\frac{4u}{(1+h)^2}
 -\alpha_0\left(\frac{3}{2}+2hJ(r)\right)
 \le \xi h-5uh^2\le\frac{\xi^2}{20u}.
\end{align*}
Consequently, for $\alpha=\alpha_0+\frac{\xi^2}{30u}$,
\begin{align}
 1-\frac{4u}{(1+h)^2}
 \le\alpha\left(\frac{3}{2}+2hJ(r)\right)
 \qquad(0\le h\le1). \label{eq:balance}
\end{align}

Fix a family of ordered subforests satisfying \eqref{eq:copies}. For each $e\in\edges$, choose a subforest containing $e$ uniformly at random, independently over all edges and independently of the point choices. If no point covers $e$, assign it to the chosen subforest.

Fix a subforest of index $k$ and an edge $e$ in it. Let $\mathcal P$ consist of the earlier edges of $\edges$ in this subforest that conflict with $e$. We have $|\mathcal P|\le k-1$. Condition on the point choices at the centers of the stars in the subforest. The leaves of its edges are distinct, so their point choices remain independent. By Lemma~\ref{lem:points}, the conditional probability that an edge $f\in\mathcal P$ is left uncovered is at most $1-\frac{4u}{(1+h_f)^2}+O(q^{-1})$. To obtain the probability that $f$ is assigned to the fixed subforest, divide by the number of subforests containing $f$. By \eqref{eq:copies} and \eqref{eq:balance}, the result is at most $\frac{\alpha+o(1)}{\ell}$. The assignment indicators are conditionally independent. Thus the probability that the number of edges of $\mathcal P$ assigned to this subforest exceeds
\begin{align}
 \frac{(\alpha+o(1))k}{\ell}+\theta^{\frac{3}{8}}
 \label{eq:load}
\end{align}
is at most $\exp(-\Omega(\theta^{\frac{1}{4}}))$, by the Chernoff bound and $\frac{k}{\ell}=O(\sqrt\theta)$. This bound holds after averaging over the point choices at the centers.

For each $v$ and $j$, Lemma~\ref{lem:points} and independence over neighbors show that $\Prob(|N(v)\cap V_j|>D_q+D_q^{\frac{2}{3}})\le \exp(-\Omega(D_q^{\frac{1}{3}}))$. These degree bounds and all bounds in~\eqref{eq:load} hold simultaneously with positive probability. Indeed, a degree event uses only the point choices at neighbors of its vertex. A load event uses point choices at endpoints of earlier conflicting edges and the copy choices of these edges. All these variables are within distance $2$ of the endpoints of the edge defining the load event. After the forests have been fixed, disjoint sets of these independent variables give independent events. Within any fixed radius there are polynomially many edges in $\theta$, and the numbers $N$ and $\ell m$ of indices and copies are polynomial as well. Each event therefore depends on at most $\theta^{O(1)}$ others. Since $D_q$ has order $\theta^{\frac{3}{4}}$, the symmetric Lov\'asz Local Lemma applies.

Fix such an outcome. Each induced subgraph $G[V_j]$ has maximum degree at most $D_q+D_q^{\frac{2}{3}}$. By Theorem~\ref{thm:main}, it has a strong edge coloring with at most $c\lceil D_q+D_q^{\frac{2}{3}}\rceil^2$ colors. To apply the theorem with this degree bound, one may first adjoin a disjoint star of degree $\lceil D_q+D_q^{\frac{2}{3}}\rceil$. Assign every edge of $\edges$ covered by a point to one such point and retain its color there. Any two edges of $G[V_j]$ that conflict in $G$ also conflict in $G[V_j]$, since this subgraph is induced. With disjoint palettes for the points, the number of colors is at most $(cu+o(1))\theta^2$, since $\frac{(q+1)^2}{N}\to1$. Color the remaining edges greedily in the order of their assigned copies, using palettes disjoint from one another and from the point palettes. By~\eqref{eq:load} these palettes use at most
\begin{align*}
 (\alpha+o(1))\sum_{k=1}^{m}k+
 O\!\left(\ell m(1+\theta^{\frac{3}{8}})\right)
   =\left(\frac{\alpha}{2}+o(1)\right)\theta^2.
\end{align*}
Consequently $\edges$ admits a strong coloring with at most
\begin{align}
 \left(cu+\frac{1-4u}{3}+\frac{\xi^2}{60u}+o(1)\right)\theta^2
 \label{eq:total}
\end{align}
colors.

\begin{proof}[Proof of Theorem~\ref{thm:ore}]
Let $C=0.333315874$ and let $K=\lfloor C\theta^2\rfloor$. Suppose that $G$ has no strong edge coloring with $K$ colors. Let $\edges\subseteq E(G)$ be inclusion-minimal among the edge sets with no such coloring, keeping all conflicts of $G$. Every $e=xy\in\edges$ conflicts with at least $K$ edges of $\edges$. The edges with an endpoint in $B=N(x)\cup N(y)$ consist of $e$ and all edges conflicting with it. Their number is $\frac{1}{2}(\sum_{z\in B}d(z)+|\partial B|)>C\theta^2$. For $v=x,y$, the sum of degrees in $N(v)$ is at most $d(v)(\theta-d(v))\le\frac{\theta^2}{4}$. It follows that $R_e>2C-\frac{1}{2}$ for every $e\in\edges$.

Let $r=\frac{1333}{8000}$, $u=\frac{32}{303}$, and $\xi=\frac{1}{10000}$. Then $r<2C-\frac{1}{2}$ and $u<\frac{1}{9}$. To bound $J(r)$ from below, substitute $x=e^{-v}$ in \eqref{eq:J} and apply $e^{-y}\ge 1-y+\frac{y^2}{2}-\frac{y^3}{6}$ for $y\ge0$. This gives
\begin{align*}
 J(r)&=\int_0^1 x^{-r}e^{-r(1-x)}\,dx\\
 &\ge \frac{2}{2-r}+\frac{2r^2}{(1-r)(3-r)(4-r)}
 >1.097013.
\end{align*}
For the first inequality, integration by parts gives $\int_0^1 x^{-r}(1-x)^j\,dx=\frac{j!}{(1-r)(2-r)\cdots(j+1-r)}$ for $0\le j\le3$. For the strict inequality, the two summands exceed $1.09088$ and $0.006133$, respectively. Since $700\cdot 1.097013=768-909\xi$, we have $8u-2\alpha_0J(r)=\frac{768-700J(r)}{909}<\xi$. Finally,
\begin{align*}
 cu+\frac{1-4u}{3}+\frac{\xi^2}{60u}
 =\frac{32c}{303}+\frac{175}{909}+\frac{101}{64\cdot10^9}
 < C.
\end{align*}
Indeed, $C-\frac{32c}{303}-\frac{175}{909} =\frac{733}{4545\cdot10^8}>\frac{101}{640\cdot10^8}$. Thus~\eqref{eq:total} gives a strong edge coloring of $\edges$ with at most $K$ colors for sufficiently large $\theta$, a contradiction.
\end{proof}

\section*{Declaration of generative AI use}
OpenAI's GPT-6.2 Astra was used to assist with proof development and text editing. The main ideas are due to the author, who has independently reviewed, verified, and edited all AI-generated content and takes full responsibility for the final manuscript.

\end{document}